\documentclass[english,a4paper]{article}
\usepackage[T1]{fontenc}
\usepackage{lmodern,amsmath,amssymb,amsthm}
\usepackage{a4wide,babel}
\pdfmapfile{+lm.map}\pdfmapfile{+symbols.map}
\usepackage[hidelinks]{hyperref}
\hypersetup{pdftitle={Slicing the hypercube requires n to the power 1-o(1) hyperplanes},pdfauthor={Xinyuan Xie}}
\theoremstyle{plain}
\newtheorem{theorem}{Theorem}
\newtheorem{lemma}[theorem]{Lemma}
\title{Slicing the hypercube requires $n^{1-o(1)}$ hyperplanes}
\author{Xinyuan Xie\\[2pt]
\small Department of Mathematics, University of California, Irvine, USA}
\date{}
\begin{document}
\maketitle

\begin{abstract}
We prove that every collection of hyperplanes slicing all edges of the $n$-dimensional hypercube has size at least $n^{1-C/\sqrt{\log n}}$ for an absolute constant $C>0$ and all sufficiently large $n$. Given a family below this bound, we construct a point on a face of dimension $n-o(n)$ and round it to a vertex at which every incident edge of the face is unsliced.
\end{abstract}

\section{Introduction}

How many hyperplanes are needed to slice every edge of the $n$-dimensional hypercube $\{-1,1\}^n$? A hyperplane \emph{slices} an edge if the endpoints lie strictly on opposite sides of the hyperplane. Let $S(n)$ denote the minimum number of hyperplanes needed to slice every edge. Since each edge changes just one coordinate, the $n$ coordinate hyperplanes give $S(n)\leq n$.

The question also arises in the study of threshold circuits for parity, as discussed in Saks's survey~\cite{saks} and in the work of Paturi and Saks~\cite{ps}. In a layered threshold circuit computing parity, some first-layer gate must distinguish the endpoints of each edge, since parity changes along that edge. A small shift of each threshold preserves the gate values and makes every separation strict. Thus the first layer has at least $S(n)$ gates.

Nisan~\cite{nisan} studied the communication needed to evaluate a single threshold gate when Alice and Bob hold disjoint parts of the input. Such a gate compares Alice's weighted sum with the threshold minus Bob's weighted sum. Once the threshold avoids the vertices, the comparison changes value across an edge precisely when its hyperplane slices that edge. Our theorem therefore gives a lower bound of $n^{1-C/\sqrt{\log n}}$ on the number of fixed comparisons of this form needed to distinguish the endpoints of every edge.

Paterson found five hyperplanes slicing every edge of the $6$-cube (see Saks~\cite{saks}). Applying his construction to disjoint blocks of six coordinates gives $S(n)\leq\lceil5n/6\rceil$. More recently, Soiffer et al.~\cite{upper} found eight hyperplanes for the $10$-cube, which gives $S(n)\leq4n/5+O(1)$ by the same argument.

It is conjectured that $S(n)=\Theta(n)$~\cite{sx}. Sauermann and Xu~\cite[Corollary~2]{bounded} proved a linear lower bound when each hyperplane has an integer normal vector with entries bounded in absolute value by a fixed $C\geq1$. In this case at least $n/(4C)$ hyperplanes are needed.

For general hyperplanes, O'Neil~\cite{oneil} showed that a single hyperplane slices at most an $O(n^{-1/2})$ fraction of the edges, which gives $S(n)=\Omega(\sqrt n)$. Fifty years later, Yehuda and Yehudayoff~\cite{yy} proved the first improvement, $S(n)=\Omega(n^{0.51})$. Klein~\cite{klein} raised this bound to $\Omega(n^{2/3}/\log^{4/3}n)$, and Sauermann and Xu~\cite{sx} improved it to $\Omega(n^{13/19}/\log^{32/19}n)$. We show that the exponent tends to one.

\begin{theorem}\label{thm:main}
There is an absolute constant $C>0$ such that, for all sufficiently large $n$,
\[
 S(n)>n^{\,1-C/\sqrt{\log n}}.
\]
\end{theorem}

\paragraph{Idea of the proof.}
Given $k$ hyperplanes, we look for a vertex on a face of the cube such that no hyperplane slices any edge of the face incident to that vertex. As in Yehuda and Yehudayoff~\cite{yy}, we fix coordinates to exclude hyperplanes whose normals have many scales. Let $F_0$ be the resulting face and let $X_0$ be its center.

We construct nested faces $F_0\supseteq F_1\supseteq\cdots\supseteq F_t$ and points $X_i\in F_i$. At step $i$, we call the rows that still need a large enough gap bad. Following Sauermann and Xu~\cite{sx}, we use these rows to choose a displacement $D_i$ in the free coordinates of $F_i$. We maximize a function with large curvature at small gaps and a penalty on $\|D_i\|_\infty$. When this norm reaches a threshold, we set aside every coordinate attaining it. The second derivative on the other coordinates bounds how many bad rows stay close. The second derivative along $D_i$ bounds how many previously good rows become close.

We fix the coordinates set aside and any others required by the matrix decomposition, using $X_i+D_i$ to choose their signs. This gives the next face $F_{i+1}$, and $X_{i+1}$ agrees with $X_i+D_i$ on its free coordinates. We increase row weights to track the gaps that must survive later rounding. The number of bad rows in the next step is at most $C/m$ times its current value. We stop at the first $t$ with no bad rows. For $m=\exp(A\sqrt{\log n})$ with a sufficiently large absolute constant $A$, we have $t\leqslant \log n/\log m=O(\sqrt{\log n})$ and fix only $o(n)$ coordinates, as shown in Section~\ref{sec:end}. We then round $X_t$ by Lemma~\ref{lem:rounding}, a consequence of Banaszczyk's theorem~\cite{ban}. Flipping any free coordinate of the resulting vertex gives an unsliced edge.

\paragraph{Organization.}
In Section~\ref{sec:prelim} we prove the rounding lemma. Section~\ref{sec:matrix} gives the decomposition of the matrix of normals and bounds the number of coordinates that we fix. In Section~\ref{sec:step} we construct one displacement and choose signs for the coordinates fixed at that step. We iterate this construction in Section~\ref{sec:end} and find an unsliced edge. The \hyperref[app:kolmogorov]{Kolmogorov appendix} records the successive attempts to prove the bound.

\section{Preliminaries}\label{sec:prelim}
Let $H_1,\ldots,H_k$ be hyperplanes in $\mathbb R^n$, with $H_i$ given by $\langle a_i,x\rangle=b_i$. We may assume $k\leqslant n$. Since there are only finitely many edges, we can perturb the coefficients to make them nonzero while preserving every strict cut.

Throughout the proof we work on faces of the cube. Write $[n]=\{1,\ldots,n\}$ and let $N_1$ be the set of free coordinates. If the coordinates in $N_2=[n]\setminus N_1$ are fixed to signs $w$, the equation of $H_i$ on the face becomes $\langle v_i,x\rangle=\lambda_i$, where
\[
 v_i=a_i|_{N_1},\qquad \lambda_i=b_i-\langle a_i|_{N_2},w\rangle.
\]
Here $v|_I$ denotes restriction to the coordinates in $I$. We update the equation in the same way each time we fix more coordinates.

We call the rows still under consideration \emph{active} and denote their index set by $K_1$. We transfer a row to $K_2=[k]\setminus K_1$ when we can choose the deleted signs so that its hyperplane misses the face. A row in $K_1$ may be rescaled. In that case we multiply $v_i$, its offset $\lambda_i$, and its scale $s_i$, when defined, by the same positive factor.

All logarithms are natural and unspecified constants are absolute. We write $A\preceq B$ if $B-A$ is positive semidefinite. The following lemma gives simultaneous bounds on the error in the rows when a point is rounded to a vertex.

\begin{lemma}[Rounding]\label{lem:rounding}
Suppose $B$ is positive definite on $\mathbb R^{N_1}$,
$B_{jj}\leqslant W^2$, and $h_i=\langle B^{-1}v_i,v_i\rangle$.
For every $E\subseteq N_1$ and $X\in[-1,1]^E$, there is
$y\in\{\pm1\}^E$ such that
\begin{equation}\label{eq:rounding}
 |\langle v_i|_E,y-X\rangle|\leqslant CW\sqrt{h_i\log n}
 \quad(i\in[k]).
\end{equation}
Also $|v_{ij}|\leqslant W\sqrt{h_i}$ for every $i,j$.
\end{lemma}

\begin{proof}
The vectors $B^{1/2}e_j$ have norm at most $W$. For a standard Gaussian
vector $G$, the random variable $\langle B^{-1/2}v_i,G\rangle$ has
variance $h_i$. A union bound shows that the intersection of the slabs
$|\langle B^{-1/2}v_i,x\rangle|\leqslant C\sqrt{h_i\log n}$
has Gaussian measure at least $3/4$.

Intersecting with a sufficiently large ball gives a convex body of Gaussian measure
at least $1/2$. Banaszczyk's theorem~\cite{ban}, applied to the vectors $B^{1/2}e_j/(5W)$, gives the
required discrepancy bound for a signing of any subset of columns.

To pass from signs to a general point, take a dyadic approximation to $(X+\mathbf1)/2$. At denominator $2^r$, use a signing on the coordinates with odd numerators and round them to even numerators. The row errors sum to the discrepancy bound times $\sum_{r\geqslant1}2^{-r}=1$. Rescaling from $0,1$ to signs and passing to the limit gives \eqref{eq:rounding}. Finally,
$|v_{ij}|=|\langle B^{-1/2}v_i,B^{1/2}e_j\rangle|\leqslant W\sqrt{h_i}$ by Cauchy--Schwarz.
\end{proof}

\section{Matrix decomposition}\label{sec:matrix}

\subsection{Two matrix optimizations}
We choose two matrices on the free coordinates. The first controls the rounding error in Lemma~\ref{lem:rounding}. The second gives the scales for the bad rows.

Let $1\leqslant w_i\leqslant n^2$ be the row weights and let $\mathcal B$ be the set of bad rows. Fix a column bound $0<W\leqslant1$ and put $\varepsilon=n^{-4}$. Consider the optimal values
\begin{align*}
 P_B&=\min_{B\succ0}\left\{\operatorname{tr}B+
 \varepsilon^2\operatorname{tr}B^{-1}
 +\sum_{i=1}^k w_i\log(\varepsilon+v_i^TB^{-1}v_i)\right\},\\
 P_\Sigma&=\max_{\Sigma\succeq0,\ \Sigma_{jj}\leqslant W^2}
 \left\{\sum_{i\in\mathcal B\cap K_1}
 \log(\varepsilon+v_i^T\Sigma v_i)-\operatorname{tr}\Sigma\right\}.
\end{align*}
The first sum includes all rows, including those in $K_2$ restricted to the free coordinates at their last scales. The minimum exists by coercivity and the maximum by compactness. We use $B$ and $\Sigma$ for the corresponding optimizers.

Write $h_i=v_i^TB^{-1}v_i$. Differentiation at the minimum gives
\begin{equation}\label{eq:stationarity}
 B^2=\varepsilon^2 I+\sum_{i=1}^k\frac{w_i v_iv_i^T}{\varepsilon+h_i}.
\end{equation}
In particular $B\succeq\varepsilon I$. Multiplying \eqref{eq:stationarity} by $B^{-1}$ and taking the trace gives $\operatorname{tr}B\leqslant n\varepsilon+\sum_i w_i$. If $\tau\leqslant\|v_i\|_2^2\leqslant1$ on $K_1$, where $\tau=1/10001$, then $h_i\geqslant\tau/(n\varepsilon+n^3)\geqslant\varepsilon$ on $K_1$ for sufficiently large $n$. Conjugating \eqref{eq:stationarity} by $B^{-1}$ gives
\begin{equation}\label{eq:weighted-frame}
 \sum_{i\in K_1} w_i
 \frac{B^{-1}v_iv_i^TB^{-1}}{h_i}\preceq2I .
\end{equation}
Applying this to one summand gives $\|B^{-1}v_i\|_2^2\leqslant2h_i/w_i$. Since $h_i\leqslant\|v_i\|_2\|B^{-1}v_i\|_2$, it follows that
\begin{equation}\label{eq:row-rounding}
 \sqrt{h_i}\leqslant\sqrt{2/w_i}\,\|v_i\|_2\qquad(i\in K_1).
\end{equation}

The second problem has a strictly feasible positive definite matrix. Its optimality conditions give multipliers $\mu_j\geqslant0$ such that
\[
 Q=I+\operatorname{diag}(\mu)
 -\sum_{i\in\mathcal B\cap K_1}\frac{v_iv_i^T}{\varepsilon+v_i^T\Sigma v_i}
 \succeq0,\qquad
 \operatorname{tr}(Q\Sigma)=0,\qquad \mu_j(\Sigma_{jj}-W^2)=0.
\]
Taking the trace against $\Sigma$ gives
$\operatorname{tr}\Sigma+\sum_j\mu_j\Sigma_{jj}\leqslant|\mathcal B\cap K_1|$.
If every $\mu_j\leqslant1$, the displayed sum of rank-one matrices is at most $2I$. Each denominator is then at least $\|v_i\|_2^2/2\geqslant\tau/2$. For sufficiently large $n$, removing $\varepsilon$ from each denominator increases the sum by at most a factor $3/2$. Thus, with $s_i^2=v_i^T\Sigma v_i$ for $i\in\mathcal B\cap K_1$,
\begin{equation}\label{eq:covariance}
 \Sigma_{jj}\leqslant W^2,\qquad
 \operatorname{tr}\Sigma\leqslant|\mathcal B\cap K_1|,\qquad
 \sum_{i\in\mathcal B\cap K_1}\frac{v_iv_i^T}{s_i^2}\preceq3I.
\end{equation}
Take $\Sigma=0$ if $\mathcal B\cap K_1=\varnothing$.

\subsection{The decomposition}

At the start of a restriction we normalize each row in $K_1$ to have norm one. During the restriction we normalize a row again whenever its squared norm drops below $\tau$. The coordinates deleted since the preceding normalization form a \emph{block} of that row. Let
\[
 a_0=\lceil10\log n\rceil,\qquad H=\lceil40\log n\rceil .
\]
After $a_0 H$ blocks in a single restriction, we transfer the row to $K_2$ and omit its last normalization. Its scale is then fixed. Once an index is marked bad it remains marked throughout this restriction, including after a transfer. The choice of columns and the matrix computations depend only on the normals, the weights and the marked rows, so the signs of the deleted coordinates can be chosen afterward.

\begin{lemma}[Matrix decomposition]\label{lem:matrix-preparation}
Suppose the weights only increase during a restriction and their final sum is $\mathcal W$. Besides deleting any prescribed columns, we delete a coordinate $j$ whenever
\[
 B_{jj}>W^2,\qquad
 \sum_{i\in K_1}w_i v_{ij}^2>W^2,\qquad\text{or}\qquad\mu_j>1.
\]
At most $C\mathcal W(\log n)^3/W^2$ coordinates are deleted by these three rules. On the remaining coordinates the three inequalities are reversed, $\tau\leqslant\|v_i\|_2^2\leqslant1$ for $i\in K_1$, and \eqref{eq:row-rounding} and \eqref{eq:covariance} hold. The same counting bound applies to any initial segment of the restriction.
\end{lemma}

\begin{proof}
We consider the sum of $P_B$, $P_\Sigma$ and $\sum_{i\in K_1}w_i\|v_i\|_2^2$. With scales, weights and membership held fixed, deleting a column decreases this sum by at least $W^2$ whenever one of the three rules applies.

For $P_B$ we use the corresponding principal submatrix of $B$ as a competitor. Its trace decreases by $B_{jj}$. Its inverse trace and the inverse quadratic forms on the restricted rows cannot increase, by the Schur complement formula. For $P_\Sigma$ we extend an optimizer for the smaller problem by zeros to get $\Sigma'$. By concavity, the objective change is at most
\[
 \operatorname{tr}\big[(\operatorname{diag}(\mu)-Q)(\Sigma'-\Sigma)\big]
 \leqslant-\mu_j W^2 .
\]
Here we used complementary slackness, $\operatorname{tr}(Q\Sigma)=0$, and $\operatorname{tr}(Q\Sigma')\geqslant0$. The third term decreases by $\sum_{i\in K_1}w_i v_{ij}^2$. The same three estimates show that deleting a prescribed column cannot increase the potential before the ensuing row updates.

The initial potential is at most $C\mathcal W\log n$. For $P_B$ test $B=\varepsilon I+P$, where $P$ projects onto the row span. For $P_\Sigma$ use $\|\Sigma\|_{\mathrm{op}}\leqslant nW^2$. The potential is bounded below by $-C\mathcal W\log n$, since each logarithm has argument at least $\varepsilon$ and $\Sigma=0$ is feasible.

For a row update, test the new minimization at its old optimizer. Its eigenvalues are at least $\varepsilon$, and both before and after normalization the affected row has norm at most one. Thus each logarithm lies between $\log\varepsilon$ and $\log(\varepsilon+1/\varepsilon)$. For the maximization an $O(\log n)$ bound holds uniformly over all feasible matrices, since $\|\Sigma\|_{\mathrm{op}}\leqslant nW^2$. A row normalization therefore costs at most $C w_i\log n$ in the potential. Increasing a weight by $t$ costs at most $Ct\log n$. Adding or removing a summand of $P_\Sigma$ costs at most $C\log n$. Each row completes at most $a_0 H$ blocks, is marked at most once and is transferred at most once. Summing these increases using the final weights gives $C\mathcal W(\log n)^3$. Dividing by $W^2$ proves the deletion bound. All the bounds apply before the rules are exhausted as well, with $\mathcal W$ the current total weight.
\end{proof}

\begin{lemma}[Excluding a transferred row]\label{lem:blocks}
In the units at the start of a restriction, a transferred row has remaining norm at most $\tau^{a_0 H/2}$. In each of its blocks $1,1+a_0,\ldots,1+(H-1)a_0$, choose a coordinate of largest absolute coefficient. If all other deleted signs are prescribed, at most one assignment to these $H$ coordinates permits the row's hyperplane to meet the remaining face. In particular, independent signs with each atom at most $3/4$ give probability at most $(3/4)^H$ of meeting it. Also, if the absolute value of the affine form at a point of the remaining face exceeds $2\sqrt n\,\tau^{a_0 H/2}$ in the starting units, the hyperplane misses the face.
\end{lemma}

\begin{proof}
In the starting units let $t_r$ be the remaining norm after block $r$, so $t_0=1$ and $t_r\leqslant\sqrt\tau\,t_{r-1}$. A selected block $r$ loses at least $(1-\tau)t_{r-1}^2$ of squared norm. Its chosen coefficient therefore has magnitude $m_r\geqslant\sqrt{1-\tau}\,t_{r-1}/\sqrt n$. In the next selected block,
\[
 m_{r+a_0}\leqslant t_{r+a_0-1}
 \leqslant \tau^{a_0/2}t_{r-1}<m_r/4 .
\]
For the last selected block, the final free tail has $\ell_1$ norm at most $\sqrt n\,\tau^{a_0/2}t_{r-1}<m_r/4$. Two assignments first differing at block $r$ give sums separated by at least $2m_r-2\sum_{\ell\geqslant1}m_{r+\ell a_0}\geqslant4m_r/3$, with the sum over later selected blocks. The free tail varies in an interval shorter than this separation. This proves uniqueness and the probability bound. The last assertion follows because any two points on the face differ by at most two in each free coordinate.
\end{proof}

\section{Construction of the point \texorpdfstring{$X$}{X}}\label{sec:step}
Let $m=\exp(A\sqrt{\log n})$, where $A$ is a sufficiently large absolute constant to be chosen in Section~\ref{sec:end}. Put $W=m^{-4}$, $\sigma=m^{-1}$ and $\ell=\log(2n)$. Assume $k\leqslant n/m^{10}$ and set
\[
 T=\left\lceil\frac{\log(n/m^{10})}{\log m}\right\rceil+2,
 \qquad u=\frac1{10(T+1)} .
\]
In phase $j<T$ write $p=m^{j+1}$ and $c=8^{-j}$. Let $X$ be the point on the current face, with free set $N_1$. All rows in the following sums are active unless otherwise indicated. Let $\mathcal B\subseteq K_1$ be the bad rows and let $b=|\mathcal B|$. Each bad row has weight $p$ and scale $s_i^2=v_i^T\Sigma v_i$ from Lemma~\ref{lem:matrix-preparation}. The other rows are called good. They have weights $1\leqslant w_i\leqslant p/m$ and scales $s_i>0$. For each active row write
\[
 f_i=v_i/s_i,\qquad g_i^0=(\langle v_i,X\rangle-\lambda_i)/s_i .
\]
The conditions at the start of the phase are
\begin{align}
 |g_i^0|&\geqslant c\sigma/\sqrt{w_i} \quad(i\in K_1\setminus\mathcal B),&
 \sum_{i\in K_1\setminus\mathcal B} f_i f_i^T&\preceq 3I,\label{eq:good-rows}\\
 \operatorname{tr}\Sigma&\leqslant b,\quad \Sigma_{jj}\leqslant W^2 \quad(j\in N_1),&
 \sum_{i\in\mathcal B} f_i f_i^T&\preceq 3I.\label{eq:bad-rows}
\end{align}
The second line follows from \eqref{eq:covariance}. For every active row these frame bounds give $\|v_i\|_2^2\leqslant3s_i^2$, so $s_i^2\geqslant\tau/3$. We stop if $b=0$.

\paragraph{Choosing the displacement.}

Set
\[
 r=c\sigma\sqrt{m/p},\qquad a=r/\sqrt m,\qquad d=C_0a^2/r ,
\]
where $C_0$ is a sufficiently large absolute constant. In particular
$d<a<r/2$ for sufficiently large $n$. Let $\phi(0)=\phi'(0)=0$
and take $\phi$ even and continuously differentiable with
\[
 \phi''(z)=
 \begin{cases}
 a^2/\max\{d,|z|\}^2 & (|z|<a),\\
 0 & (|z|>a).
 \end{cases}
\]
Thus $\phi$ is convex, $|\phi'|\leqslant2r/C_0$, and $\phi'$ is
constant on each side of $[-a,a]$. Write $\beta=br^2/u^2$.
Choose $D\in\mathbb R^{N_1}$ maximizing
\[
 \sum_i\bigl(\phi(g_i^0+\langle f_i,D\rangle)-\phi(g_i^0)
       -\phi'(g_i^0)\langle f_i,D\rangle\bigr)
   -\tfrac12\|D\|_2^2-\beta(\|D\|_\infty-u)_+^2 .
\]
Here $z_+=\max(z,0)$. The bounded derivative and the negative
quadratic ensure existence of a maximum. Put
$g_i=g_i^0+\langle f_i,D\rangle$ and $M=\|D\|_\infty$.

An old good row with $\phi'(g_i)\ne\phi'(g_i^0)$ has moved by
at least $r/2$ in its normalized gap. There are at most
$12\|D\|_2^2/r^2$ such rows. Along the line $(1+s)D$ the penalty is
$\beta((1+s)M-u)_+^2$ for $s$ near zero, including when several
coordinates attain $M$. Its derivative at zero is
$2\beta M(M-u)_+$. The first derivative of the objective and
Cauchy--Schwarz, using the joint frame bound $6I$, give
\[
 \|D\|_2^2+2\beta M(M-u)_+
 \leqslant \frac{4r\sqrt6}{C_0}
       \left(\sqrt b+\frac{\sqrt{12}}r\|D\|_2\right)\|D\|_2 .
\]
Increasing $C_0$ once and absorbing terms gives
\begin{equation}\label{eq:energy}
        \|D\|_2^2+2\beta M(M-u)_+\leqslant br^2,\qquad M\leqslant2u .
\end{equation}

If $M<u$, take $J=\varnothing$. Otherwise let $J$ be the set of
coordinates attaining $M$. Write $E=N_1\setminus J$ and
$U=\{i:|g_i|\leqslant d\}$. We have $|J|\leqslant br^2/u^2$.
Perturbations supported on $E$ leave the penalty constant in a
neighborhood of the maximum. Nonpositive symmetric second differences
of the objective therefore give
\begin{equation}\label{eq:face}
 \sum_{|g_i|<a}\frac{a^2(f_i|_E)(f_i|_E)^T}
                         {\max\{d,|g_i|\}^2}\preceq I .
\end{equation}
Terms with $|g_i|=a$ can be dropped by convexity. Along the radial
line the symmetric second difference of the penalty, divided by
$s^2$ and taken to the limit, equals $0$, $\beta M^2$ or
$2\beta M^2$ according as $M<u$, $M=u$ or $M>u$. By
\eqref{eq:energy} it is at most $8br^2$. Retaining just $U$ in the
radial second difference gives
\begin{equation}\label{eq:radial}
 \sum_{i\in U}\langle f_i,D\rangle^2
       \leqslant (d/a)^2(\|D\|_2^2+8br^2)\leqslant 9C_0^2br^2/m .
\end{equation}

\paragraph{Counting the bad rows.}
An old good row in $U$ has $|\langle f_i,D\rangle|\geqslant r/2$, so
\eqref{eq:radial} bounds their number by $36C_0^2 b/m$. For incoming
bad rows, let $P_E$ and $P_J$ denote coordinate projections on
$\mathbb R^{N_1}$. Tracing \eqref{eq:face} against the principal submatrix
$\Sigma_{EE}$ gives
\[
 \sum_{i\in U\cap\mathcal B}\|\Sigma^{1/2}P_E f_i\|_2^2
             \leqslant C_0^2 b/m .
\]
This counts, up to a factor four, those rows for which the displayed
norm is at least $1/2$. For the rest, $\|\Sigma^{1/2}f_i\|_2=1$
implies $\|\Sigma^{1/2}P_J f_i\|_2>1/2$. The incoming bad frame
bounds their number by $12\operatorname{tr}\Sigma_{JJ}\leqslant12W^2|J|=O(b/m)$.
Indeed $W^2 r^2m/u^2\leqslant 100(T+1)^2m^{-9}=o(1)$.

Mark every row in $U$ as bad, and also every old good row with
$|g_i|<|g_i^0|/2$ and $w_i<p/m^2$. Each such light row has
$|\langle f_i,D\rangle|\geqslant r\sqrt m/2$, so there are at most $12b/m$
by \eqref{eq:energy} and the old frame. Altogether the marked set
$\mathcal B_0$ has at most $C b/m$ rows for an absolute $C$.
All incoming bad rows and the old good rows that lose more than half
their gap form a group of size at most $13b$ by the same argument with
$r/2$.

Give the marked rows weight $mp$. For unmarked rows in this last group,
use weight $p$ and scale $s_i^*=s_i\min\{1,|g_i|/a\}$. Other
unmarked rows keep their weights and scales. Their combined frame on
$E$ is at most $7I$: rows with changed scale and $d<|g_i|<a$
contribute at most $I$ by \eqref{eq:face}, and the rest contribute
at most the old joint bound $6I$. Before fixing signs, the newly
assigned rows have gaps at least $a s_i^*$ and the others retain at
least half their incoming gaps.

\paragraph{Fixing the signs.}
Apply Lemma~\ref{lem:matrix-preparation} with the new weights and prescribe the deletion of $J$, one coordinate at a time. Normalize rows and record blocks after each deletion as in Section~\ref{sec:matrix}. In the estimates below, $v_i,s_i,w_i$ are the incoming values, including $w_i=p$ on incoming bad rows. For each unmarked row put $t_i=|g_i|/8$. Then
\[
                  w_i t_i^2\geqslant c^2\sigma^2/(256m^3).
\]
For newly assigned rows use $w_i\geqslant p/m^2$ and $|g_i|>d$; the
other rows retain at least half their incoming gap. Let $P$ denote the reserved coordinates and $\widetilde{\mathcal B}$ the marked rows, initially $P=\varnothing$ and $\widetilde{\mathcal B}=\mathcal B_0$. Whenever a row has been both marked and transferred in this preparation, add its $H=\lceil40\log n\rceil$ selected block coordinates from Lemma~\ref{lem:blocks} to $P$. Mark any previously unmarked row active at the start of the preparation for which
\[
 \sum_{j\in P}v_{ij}^2> t_i^2s_i^2/(C_1\ell),
\]
and raise its weight to $mp$. Here $v_i,s_i$ are in the incoming units and $C_1$ is a sufficiently large absolute constant. Continue until the preparation, marking and reservation rules are exhausted. All reserved coordinates have already been deleted and their signs are still unassigned.

Since $|P|\leqslant H|\widetilde{\mathcal B}|$, summing the marking test and using $s_i^2\geqslant\tau/3$, the lower bound on $w_i t_i^2$, and the old column bound $\sum_i w_i v_{ij}^2\leqslant W^2$ gives
\[
 |\widetilde{\mathcal B}\setminus\mathcal B_0|
       \leqslant C c^{-2}m^{-3}\ell^2 |\widetilde{\mathcal B}|.
\]
We choose $A$ below so that this coefficient is at most $1/2$ in every phase. Consequently at most $2|\mathcal B_0|$ rows are marked, and the total increase in the weights is at most $Cbp$. The same bounds hold at any intermediate stage of this restriction.

In the iteration $X$ starts at zero, and each displacement has norm at most $2u$ by \eqref{eq:energy}. Therefore the coordinates of $X+D$ have absolute value at most $2u(j+1)<1/2$. First fix the unreserved deleted signs using Lemma~\ref{lem:rounding} with the incoming matrix and point $X+D$. By \eqref{eq:row-rounding} and $\|v_i\|_2\leqslant\sqrt3\,s_i$, the error in an unmarked row is at most
\[
 CWs_i\sqrt{\ell/w_i}\leqslant t_i s_i
 \qquad\text{if}\qquad Cc^{-1}m^{-3/2}\sqrt\ell\leqslant1.
\]
Choose the reserved signs independently with means $(X+D)_j$. For each unmarked row, the marking test and Hoeffding's inequality bound the probability of error greater than $t_i s_i$ by $2\exp(-C_1\ell/2)$. For $C_1$ sufficiently large, the probability that any unmarked row has error above its allowance is at most $1/8$.

For a transferred marked row, condition on all reserved signs outside its selected $H$ coordinates. Each sign has atoms of size at most $3/4$, so Lemma~\ref{lem:blocks} bounds the probability of meeting the remaining face by $(3/4)^H$. A union bound over these rows leaves positive probability that all are excluded and the unmarked rows have the claimed rounding error. Fix such a choice of signs.

The two rounding errors retain at least $3/4$ of the gap of every unmarked row at $X+D$. A transferred unmarked row has variation at most $2\sqrt n\,\tau^{a_0 H/2}$ on the remaining face in its starting normalized units. This is smaller than its retained gap: in the incoming units $t_i s_i\geqslant C^{-1}c\sigma/(m^{3/2}\sqrt{w_i})$, with $w_i\leqslant n^2$ and $c\geqslant8^{-T}$. Normalizing at the start of the restriction only increases the gap in these units, since the incoming norm is at most one. Hence Lemma~\ref{lem:blocks} excludes these rows as well. The new point is the restriction of $X+D$ to the free coordinates.

Use the assigned scales for the remaining good rows, multiplying them by the same factors as their rows at each normalization. Then double these scales. The good frame bound becomes at most $7I/4\preceq3I$. A row assigned weight $p$ had gap at least $a s_i^*$ before assigning signs, where $a=c\sigma/\sqrt p$. Each other good row had at least half its incoming gap. It follows in both cases that the new normalized gap is at least $(c/8)\sigma/\sqrt{w_i^{\rm new}}$, where $w_i^{\rm new}$ is its new weight. The remaining marked rows are the new bad rows and have weight $mp$. The covariance at the end of the restriction is the one for these rows. Thus \eqref{eq:good-rows} and \eqref{eq:bad-rows} hold with $p,c$ replaced by $mp,c/8$.

\section{Proof of Theorem~\ref{thm:main}}\label{sec:end}

\paragraph{Parameters and iteration.}
Choose an absolute $C_2\geqslant2$ that dominates the constants in the bounds for the bad count and the weight increase. Take $A$ sufficiently large that $A^2>4(1+\log C_2+\log 64)$. For sufficiently large $n$,
\[
 T\leqslant\frac{\log n}{\log m},\qquad m^{T+1}\leqslant n/m^6<n^2 .
\]
The choice of $A$ gives
\[
 64^T m^{-3}\ell^2=o(1),\qquad
 8^T m^{-3/2}\sqrt\ell=o(1),\qquad
 C_2^T\leqslant m^{1/4}.
\]
These inequalities ensure the marking and rounding conditions in every phase.

Initially every row is bad with weight $m$. Apply Lemma~\ref{lem:matrix-preparation} and choose uniform independent signs on the deleted coordinates. By Lemma~\ref{lem:blocks} and a union bound, there is a choice for which every transferred row misses the face. Take $X=0$ on the free coordinates.

Let $b_j$ be the number of bad rows and $\mathcal W_j$ the total weight, including transferred rows, at the start of phase $j$. The bounds in Section~\ref{sec:step} give
\[
 b_{j+1}\leqslant C_2 b_j/m,\qquad
 \mathcal W_{j+1}-\mathcal W_j\leqslant C_2 m^{j+1}b_j .
\]
Thus $b_j\leqslant k(C_2/m)^j$ and $\mathcal W_j\leqslant3kmC_2^T$ for $j\leqslant T$. By Lemma~\ref{lem:matrix-preparation}, the total number of ordinary deletions, including in the initial restriction, is at most
\[
 C(T+1)kmC_2^T\ell^3/W^2
 \leqslant Cn(T+1)C_2^T\ell^3/m=o(n).
\]
All prescribed deletions together cost at most $C(T+1)^3 k=o(n)$ by \eqref{eq:energy} and $r\leqslant1$. These estimates also bound any partial restriction, so no restriction exhausts the free coordinates. If we reach phase $T$, then $b_T\leqslant C_2^T/m^2<1$, since $m^T\geqslant (n/m^{10})m^2$. We therefore obtain a face with $n-o(n)$ free coordinates and no bad rows.

\paragraph{Rounding and an unsliced edge.}
Let $B_*$ be the matrix on this final face. The good frame bound gives $\|v_i\|_2\leqslant\sqrt3\,s_i$. By Lemma~\ref{lem:matrix-preparation} we have $(B_*)_{jj}\leqslant W^2$ and $\sqrt{v_i^TB_*^{-1}v_i}\leqslant C s_i/\sqrt{w_i}$ for each active row. Apply Lemma~\ref{lem:rounding} to round $X$ to one vertex $y$. By the rounding bound and the coefficient bound in that lemma, rounding and then flipping any one free coordinate change the value of row $i$ from its value at $X$ by at most
\[
 C W(\sqrt\ell+2)s_i/\sqrt{w_i}
 <8^{-T}\sigma s_i/\sqrt{w_i}.
\]
This is smaller than the gap of row $i$ at $X$. Thus every edge of the face incident to $y$ has both endpoints strictly on the same side of every active hyperplane. The transferred hyperplanes miss the face. Since the initial perturbation preserved all strict cuts, each of these edges is unsliced in the original family as well. This proves Theorem~\ref{thm:main} with $C=10A$.\hfill$\square$

\section*{Kolmogorov appendix}\label{app:kolmogorov}\addcontentsline{toc}{section}{Kolmogorov appendix}
The conversations below record how much effort each question required of AI, which parts of the argument it struggled with, and where further attempts were needed. The goal is to approximate the boundary between what AI can establish in mathematics and what remains unknown, in the hope of further consolidating the foundations of mathematics. The following shared conversations reach the $8/9$ exponent, and the rest of the results are more ad hoc and are hard to share.

\medskip\noindent
\url{https://chatgpt.com/share/6b189d65-90c0-83e8-b725-83db4c5dbaf9}\\[3pt]
\url{https://chatgpt.com/share/6b0a6c5d-f874-83e8-8a07-2ef383ec5c28}\\[3pt]
\url{https://chatgpt.com/share/6b0a6c22-40ec-83e8-970b-bb721bf3bcd1}
\phantomsection
\end{document}